\documentclass[11pt]{article}
\usepackage[a4paper,margin=28mm]{geometry}
\usepackage[T1]{fontenc}
\usepackage{lmodern}
\usepackage{microtype}
\usepackage{amsmath,amssymb,amsthm,mathtools}
\usepackage{xcolor}
\usepackage[colorlinks=true,linkcolor=blue!50!black,citecolor=blue!50!black,urlcolor=blue!50!black]{hyperref}
\usepackage{enumitem}

\numberwithin{equation}{section}
\newtheorem{theorem}{Theorem}[section]
\newtheorem{proposition}[theorem]{Proposition}
\newtheorem{lemma}[theorem]{Lemma}
\newtheorem{corollary}[theorem]{Corollary}
\theoremstyle{remark}
\newtheorem{remark}[theorem]{Remark}
\newcommand{\R}{\mathbb R}
\newcommand{\Pp}{\mathbb P}
\newcommand{\Qq}{\mathbb Q}
\newcommand{\E}{\mathbb E}
\newcommand{\1}{\mathbf 1}
\newcommand{\dd}{\,\mathrm d}
\newcommand{\Aflat}{\mathsf A}
\DeclareMathOperator{\Ent}{Ent}
\DeclareMathOperator{\Leb}{Leb}
\title{Spatial minimum of the stochastic heat equation\protect\\with flat initial data}
\author{Fei Pu}
\date{}

\begin{document}
\maketitle
\begin{abstract}
We determine the almost-sure asymptotic behavior of the spatial minimum of
the one-dimensional stochastic heat equation with linear multiplicative
space-time white noise and constant initial condition one. For each fixed
$t>0$, almost surely,
\[
\lim_{N\to\infty}
\frac{\log\min_{x\in[0,N]}u(t,x)}{(\log N)^{2/5}}
=-\left(\frac{15\pi\sqrt t}{8\sqrt2}\right)^{2/5}.
\]
The key ingredient is the sharp fixed-time left-tail asymptotic
$\log\Pp(\log u(t,0)<-R)
\sim-8\sqrt2\,R^{5/2}/(15\pi\sqrt t)$.
We prove its upper bound by convolving Green's functions from two independent noise
slabs and averaging over a spatial translation. The lower bound uses a
Cameron--Martin shift by a bounded truncation of a collapsing parabolic
potential, with the shifted first moment evaluated by the Brownian Laplace
principle. Association and spatial covariance decay then transfer the
one-point tail to the almost-sure minimum on growing intervals.
\end{abstract}

\section{Introduction and main result}

Let $W$ be a centered Gaussian white noise on $[0,\infty)\times\R$ with
covariance
\[
\E[W(\varphi)W(\psi)]
=\int_0^\infty\int_\R\varphi(s,y)\psi(s,y)\dd y\dd s,
\qquad \varphi,\psi\in L^2([0,\infty)\times\R).
\]
We consider the stochastic heat equation
\begin{equation}\label{eq:she}
\partial_tu=\frac12\partial_{xx}u+u\, \xi,
\qquad u(0,x)=1,
\end{equation}
where $\xi$ denotes the space-time white noise, which is the distributional derivative of $W$. As usual, we regard \eqref{eq:she} as shorthand for the 
following mild equation
\begin{equation}\label{eq:mild}
u(t,x)=1+\int_0^t\int_\R p_{t-s}(x-y)u(s,y)W(\dd s,\dd y),
\end{equation}
where $p_t(x)=\frac{1}{\sqrt{2\pi t}}e^{-x^2/(2t)}$; see Walsh~\cite{Walsh} and
Dalang--Sanz-Sol\'e~\cite{DS26}.
The solution is strictly positive  for $t>0$ by Mueller~\cite{Mueller91}. Thus
$h(t,x)=\log u(t,x)$ is well defined. It is the Hopf--Cole solution of
the Kardar--Parisi--Zhang (KPZ) equation with flat initial data $h(0,x)=0$,
formally written as
\[
\partial_t h=\frac12\partial_{xx}h+\frac12(\partial_xh)^2+\xi.
\]

The study of spatial maxima and high peaks of stochastic heat equations
was initiated by Conus--Joseph--Khoshnevisan~\cite{CJK13} and
Conus--Khoshnevisan~\cite{CK12}. The former investigated the growth of
spatial maxima at fixed positive times, while the latter studied the
 location of the  high peaks for a family
of stochastic heat and wave equations. Subsequently,
Chen~\cite{Che16} established precise spatial asymptotics for the
maximum of a more general class of parabolic Anderson models, which
includes~\eqref{eq:she}. In particular, \cite[Theorem~1.7]{Che16} gives, for each fixed $t>0$, almost surely,
\[
\lim_{N\to\infty}
\frac{\max_{x\in[0,N]}h(t,x)}{(\log N)^{2/3}}
=\frac34\left(\frac{2t}{3}\right)^{1/3}.
\]
Related spatial asymptotics have also been established for the parabolic
Anderson model driven by spatially rough Gaussian noise by
Chen--Hu--Nualart--Tindel~\cite{CHNT17}, and for the stochastic heat
equation with compactly supported initial data by
Huang--L\^e~\cite{HL19}. These works further develop the study of spatial
growth and large values of the solution.

Small values of the
solution have also been studied through the geometry of valleys.
Khoshnevisan--Kim--Mueller~\cite{KKM24} obtain long-time bounds on the
width of valleys and on the decay of the supremum of the solution over
them.

Spatial minima have also been studied for Airy processes, which arise as
spatial profiles in KPZ scaling limits. Basu--Bhattacharjee~\cite{BB24}
established precise almost-sure asymptotics for the maxima and minima of
the Airy$_1$ and Airy$_2$ processes over growing intervals. Their minima
have order $-(\log N)^{1/3}$. Here we study the stochastic heat equation
at a fixed positive time and let the length of the spatial interval tend
to infinity. This differs from first taking the large-time KPZ scaling
limit: our spatial minimum of the logarithmic solution has order
$-(\log N)^{2/5}$. Our main result identifies its exact leading constant.

\begin{theorem}\label{thm:main}
For each fixed $t>0$, almost surely,
\begin{equation}\label{eq:growing-minimum}
\lim_{N\to\infty}
\frac{\min_{x\in[0,N]}h(t,x)}{(\log N)^{2/5}}
=-\left(\frac{15\pi\sqrt t}{8\sqrt2}\right)^{2/5}.
\end{equation}
\end{theorem}

The key ingredient in Theorem~\ref{thm:main} is the precise left-tail
probability of the solution at a single point. The tail exponent $5/2$
leads to the spatial-minimum scale $(\log N)^{2/5}$, while its coefficient
determines the constant in the theorem. To pass from the one-point tail
to the spatial minimum, we combine a compact-interval tail estimate with
association and Gaussian spatial covariance decay, adapting the strategy
of \cite[Theorem~1.4]{Pu25}.

\begin{theorem}\label{thm:left-tail}
For every $t>0$,
\begin{equation*}
\lim_{R\to\infty}\frac{\sqrt t}{R^{5/2}}
\log\Pp\bigl(h(t,0)<-R\bigr)=-\frac{8\sqrt2}{15\pi}.
\end{equation*}
\end{theorem}

The asymptotic in Theorem~\ref{thm:left-tail} was predicted in the
physics literature. Kolokolov--Korshunov~\cite{KK} and
Meerson--Katzav--Vilenkin~\cite{MKV} obtained the same exponent and
coefficient by identifying the most likely noise configuration producing
a large negative height. Smith--Meerson~\cite{SM} obtained the same
leading coefficient in their analysis of the short-time height
distribution. To our knowledge, Theorem~\ref{thm:left-tail} gives the first
rigorous proof of the predicted sharp lower-tail asymptotic for flat
initial data at every fixed positive time.

Corwin--Ghosal~\cite{CGnw} proved sharp narrow-wedge lower-tail
estimates. Cafasso--Claeys~\cite{CC22} subsequently obtained precise
lower-tail asymptotics for narrow-wedge initial data by a
Riemann--Hilbert analysis of the associated Fredholm determinant,
refining the estimates of Corwin--Ghosal. For general initial data,
Corwin--Ghosal's bounds~\cite{CGgeneral}
give a $5/2$ upper bound on the deep lower-tail probability.  Lin--Tsai~\cite{LT} prove a short-time
large-deviation principle and analyze its narrow-wedge rate function. The
short-time limit in that work differs from the fixed-time limit in
Theorem~\ref{thm:left-tail}. In subsequent work,
Lin--Tsai~\cite{LT25} study the lower-tail limit of the minimizer of the
Freidlin--Wentzell variational problem with delta initial data and prove
convergence of the associated logarithmic solution to an explicit profile.
Their rigorous analysis of a collapsing parabolic control is closely
related to the deterministic construction used here. Our lower bound uses
bounded truncations of the flat-data control and transfers a deterministic
first-moment estimate to a stochastic probability bound by relative entropy,
with physical time held fixed throughout.

The paper is organized as follows. Section~\ref{sec:upper} establishes
an inequality comparing the flat and narrow-wedge solutions and uses it
to obtain the sharp probability upper bound. Section~\ref{sec:control}
constructs the collapsing potential, evaluates its action and cost, and
proves the stability of the path infimum under bounded truncation.
Section~\ref{sec:lower} combines a Gaussian change of measure,
Feynman--Kac asymptotics, and an entropy inequality to prove the matching
lower bound and complete the proof of Theorem~\ref{thm:left-tail}.
Section~\ref{sec:consequences} 
proves Theorem~\ref{thm:main} using association and spatial covariance
decay. The appendix
explains the motivation for the collapsing potential.

\section{The sharp upper bound on left-tail probability}\label{sec:upper}

We establish the sharp upper bound on the left-tail probability in this section, using properties of the Green's function for the stochastic heat equation. 
Write $K_W(s,a;r,b)$ for the Green's function from $(s,a)$ to $(r,b)$,
where $s<r$. For fixed $(s,a)$, it solves the stochastic heat equation
\[
\begin{cases}
\partial_r K_W(s,a;r,b)
=\frac12\partial_b^2 K_W(s,a;r,b)
+K_W(s,a;r,b)\,\xi(r,b),\qquad r>s,\ b\in\R,\\
K_W(s,a;s,\cdot)=\delta_a.
\end{cases}
\]
with the initial condition understood in the sense of measures. The
 mild formulation is
\begin{equation}\label{eq:green-mild}
\begin{split}
K_W(s,a;r,b)
={}&p_{r-s}(b-a)
+\int_s^r\int_\R p_{r-v}(b-y)K_W(s,a;v,y)W(\dd v,\dd y).
\end{split}
\end{equation}
We use its jointly continuous, positive version
on $\{s<r\}$; see \cite{chris} for more information 
on Green's functions. In particular,
\begin{equation}\label{eq:kernel-flat}
u(t,x)=\int_\R K_W(0,y;t,x)\dd y.
\end{equation}

We introduce the following transformations of the noise. For $\varphi\in
L^2([0,t]\times\R)$, define
\begin{align*}
\check W(\varphi)&=W\bigl((s,z)\mapsto\varphi(t-s,z)\bigr),\\
W^{[v]}(\varphi)&=W\bigl((s,z)\mapsto\varphi(s,z-vs)\bigr).
\end{align*}
For a time shift $h\ge0$ and a spatial shift $c\in\R$, also define
white noise $W^{(h,c)}$ on $[h,h+t]\times\R$ by
\[
W^{(h,c)}(\varphi)
=W\bigl((s,z)\mapsto\varphi(s+h,z+c)\bigr),
\qquad \varphi\in L^2([h,h+t]\times\R).
\]
Thus, formally, $\xi^{(h,c)}(s,z)=\xi(s-h,z-c)$.
The time-space translation is a surjective isometry from
$L^2([h,h+t]\times\R)$ to $L^2([0,t]\times\R)$;
the other transformations are surjective isometries of the
real Hilbert space $L^2([0,t]\times\R)$. Hence, for example,
\[
\E[W^{[v]}(\varphi)W^{[v]}(\psi)]
=\int_0^t\int_\R\varphi(s,z)\psi(s,z)\dd z\dd s.
\]
The same covariance calculation holds for time reversal and time-space
translation, on their respective time slabs.
Since these families are centered and jointly Gaussian, the covariance
identity proves that each is a white noise with the original law. If $W_1$ and $W_2$ are independent, then any of the above
transformations applied to $W_1$, with fixed deterministic parameters,
produces a white noise that remains independent of $W_2$.

The following identities for Green's function are taken from 
\cite[Proposition 2.2 and  Theorem 2.5]{chris}.

\begin{lemma}\label{lem:symmetry}
The following identities hold for the Green's function.
\begin{enumerate}[label=\textup{(\roman*)},leftmargin=*]
\item If $s<v<r$, then
\begin{equation}\label{eq:flow}
K_W(s,a;r,b)=\int_\R K_W(s,a;v,y)K_W(v,y;r,b)\dd y.
\end{equation}
\item On a slab $[0,t]$, let $\check W$ be the pushforward of $W$ under
$(s,y)\mapsto(t-s,y)$. Then
\begin{equation}\label{eq:reverse}
K_W(0,a;t,b)=K_{\check W}(0,b;t,a).
\end{equation}
\item Let $W^{(h,c)}$ be the time-space translate defined above, with
$h\ge0$ and $c\in\R$. Then
\begin{equation}\label{eq:translate}
K_{W^{(h,c)}}(h,a+c;h+t,b+c)=K_W(0,a;t,b).
\end{equation}
\item If $Z(t,x)=K_W(0,0;t,x)$, then
\begin{equation}\label{eq:shear}
Z(t,x)\stackrel{\mathrm d}{=}e^{-x^2/(2t)}Z(t,0).
\end{equation}
\end{enumerate}
The transformed noises in \textup{(ii)--(iv)} have the white-noise law
on their respective time slabs.
\end{lemma}

To derive the sharp upper bound on the left-tail probability, we first prove a comparison that is valid at every threshold. Denote by
$Z(t,x)$ the narrow-wedge solution, with initial measure $\delta_0$.

\begin{proposition}\label{prop:comparison}
For every $t>0$, $a>0$, and $L>0$,
\begin{equation}\label{eq:comparison}
\Pp(u(t,0)<a)^2
\le 2\Pp\left(Z(2t,0)\le\frac{a^2}{L}e^{L^2/(4t)}\right).
\end{equation}
\end{proposition}

\begin{proof}
Let $W_1,W_2$ be independent white noises on time slabs of length $t$.  Set
\[
M_1=\int_\R K_{W_1}(0,0; t, y)\dd y,\quad M_2=\int_\R K_{W_2}(0,y;t,0)\dd y.
\]
By time reversal~\eqref{eq:reverse}, 
$
M_1=\int_\R K_{\check W_1}(0,y;t,0)\dd y.
$
It follows from ~\eqref{eq:kernel-flat} that $M_1,M_2$
are independent copies in law of $u(t,0)$.
Define 
\begin{equation*}
C(x)=\int_\R K_{W_1}(0,0; t, y) K_{W_2}(0,y-x;t,0)\dd y.
\end{equation*}
Tonelli's theorem gives the identity
\begin{equation*}
\int_\R C(x)\dd x=M_1M_2.
\end{equation*}

We claim that
\begin{equation}\label{eq:Cmarginal}
C(x)\stackrel{\mathrm d}{=}Z(2t,x).
\end{equation}
To see this, if $\varphi\in
L^2([0,2t]\times\R)$, set
\[
\widehat W_x(\varphi)
=W_1\bigl((s,z)\mapsto\varphi(s,z)\bigr)
+W_2\bigl((s,z)\mapsto\varphi(t+s,z+x)\bigr),
\]
where both terms are integrated over $0<s<t$. The two terms are
independent centered Gaussian variables. Changing variables in the second
term shows that their covariances add to the $L^2([0,2t]\times\R)$
inner product. Hence $\widehat W_x$ is white noise.
 Formally, the concatenated noise is
\[
\widehat\xi_x(s,z)=
\begin{cases}
\xi_1(s,z),&0<s<t,\\
\xi_2(s-t,z-x),&t<s<2t.
\end{cases}
\]
On the first slab it coincides with $W_1$, so
\begin{equation*}
K_{\widehat W_x}(0,0;t,y)
=K_{W_1}(0,0;t,y).
\end{equation*}
The restriction of $\widehat W_x$ to the second slab is precisely
$W_2^{(t,x)}$. Applying the time-space translation identity
\eqref{eq:translate} with $h=t$, $c=x$, $a=y-x$, and $b=0$ gives
\begin{equation*}
K_{\widehat W_x}(t,y;2t,x)
=K_{W_2}(0,y-x;t,0).
\end{equation*}
 Applying the
identity~\eqref{eq:flow} at the intermediate time $t$ now yields
\begin{equation*}
\begin{split}
K_{\widehat W_x}(0,0;2t,x)
&=\int_\R K_{\widehat W_x}(0,0;t,y)
K_{\widehat W_x}(t,y;2t,x)\dd y\\
&=\int_\R K_{W_1}(0,0;t,y) K_{W_2}(0,y-x;t,0)\dd y
=C(x).
\end{split}
\end{equation*}
The additional fact that $\widehat W_x$ has the law of white noise then
gives $K_{\widehat W_x}(0,0;2t,x)\stackrel{\mathrm d}{=}Z(2t,x)$,
proving~\eqref{eq:Cmarginal}.

Let $E_a=\{M_1<a,M_2<a\}$. On $E_a$, using the inequality
\[
\frac{a^2}{L}\Leb\{x\in[-L,L]:C(x)>a^2/L\}
\le\int_{-L}^{L}C(x)\dd x
\le\int_\R C(x)\dd x<a^2,
\]
we obtain 
$
\Leb\{x\in[-L,L]:C(x)>a^2/L\}<L.
$
Consequently, 
\[
L\1_{E_a}\le\int_{-L}^{L}\1_{\{C(x)\le a^2/L\}}\dd x.
\]
Taking expectations and using independence and~\eqref{eq:Cmarginal} gives
\[
\Pp(u(t,0)<a)^2
\le\frac1L\int_{-L}^{L}\Pp(Z(2t,x)\le a^2/L)\dd x.
\]
By~\eqref{eq:shear}, for $|x|\le L$ the integrand is at most
$\Pp(Z(2t,0)\le a^2e^{L^2/(4t)}/L)$. This proves the proposition.
\end{proof}

\begin{remark}
Optimizing the deterministic threshold factor in~\eqref{eq:comparison}
over $L$ gives $L=\sqrt{2t}$ and
\[
\Pp(u(t,0)<a)^2
\le2\Pp\left(Z(2t,0)\le\frac{e^{1/2}}{\sqrt{2t}}a^2\right).
\]
This optimization is unnecessary for the leading asymptotic, since $t$ is
fixed and all such threshold factors give only an additive constant in the
logarithmic height.
\end{remark}

Proposition~\ref{prop:comparison} bounds the left-tail probability of $u(t,0)$ in terms of that of $Z(2t,0)$. We record the following narrow-wedge input. 

\begin{lemma}\label{lem:nw}
For every fixed $T>0$,
\begin{equation}\label{eq:nw}
\limsup_{S\to\infty}S^{-5/2}
\log\Pp(\log Z(T,0)\le-S)
\le-\frac{4\sqrt2}{15\pi\sqrt T}.
\end{equation}
\end{lemma}

\begin{proof}
We extract the fixed-time consequence of the Corwin--Ghosal theorem
\cite[Theorem 1.1]{CGnw} (see also 
\cite[Proposition 1.10]{CGgeneral}). Put $\theta=T/2$ and
\[
\Upsilon_\theta=
\frac{\log Z(2\theta,0)+\theta/12}{\theta^{1/3}}.
\]
For every $\epsilon,\delta\in(0,1/3)$, and all sufficiently large $s$ at
this fixed $\theta>0$, the theorem states that
\begin{equation*}
\begin{split}
\Pp(\Upsilon_\theta\le-s)\le{}&
\exp\left[-\frac{4(1-\epsilon)}{15\pi}\theta^{1/3}s^{5/2}\right]\\
&+\exp[-K_1s^{3-\delta}-\epsilon s\theta^{1/3}]
+\exp[-(1-\epsilon)s^3/12],
\end{split}
\end{equation*}
where $K_1>0$. 
Set $s=(S-\theta/12)/\theta^{1/3}$. The first exponent divided by
$S^{5/2}$ tends to $-4(1-\epsilon)/(15\pi\sqrt\theta)$.
Since $3-\delta>5/2$, the other two terms are negligible on this scale.
 Send $\epsilon\downarrow0$,
and use $\theta^{-1/2}=\sqrt2\,T^{-1/2}$ to obtain~\eqref{eq:nw}.
\end{proof}

For the remainder of the paper, set
\begin{equation*}
\Aflat=\frac{8\sqrt2}{15\pi}.
\end{equation*}

\begin{proposition}\label{prop:upper}
For each fixed $t>0$,
\[
\limsup_{R\to\infty}\frac{\sqrt t}{R^{5/2}}
\log\Pp(h(t,0)<-R)\le-\Aflat.
\]
\end{proposition}

\begin{proof}
In Proposition~\ref{prop:comparison}, take $a=e^{-R}$ and $L=1$.
Writing $p_R=\Pp(h(t,0)<-R)$, we obtain
\[
p_R^2\le2\Pp\bigl(\log Z(2t,0)\le-2R+1/(4t)\bigr).
\]
Lemma~\ref{lem:nw} with $T=2t$ therefore yields
\[
\limsup_{R\to\infty}\frac{\sqrt t}{R^{5/2}}\log p_R
\le-\frac12\frac{4\sqrt2}{15\pi\sqrt2}\,2^{5/2}
=-\frac{8\sqrt2}{15\pi},
\]
which proves the result. 
\end{proof}

\section{The collapsing deterministic potential}\label{sec:control}

To prove the matching probability lower bound, we will shift the noise
by a negative deterministic potential so that $h(t,0)<-R$ becomes typical
under the shifted measure. The quantities $J(q)$ and $I(q)$ defined below
measure, respectively, the exponential decay rate of the shifted first
moment and the cost of the change of measure. As shown in
Section~\ref{sec:lower}, a bounded potential with $J(q)>1$ yields a
lower bound with coefficient $I(q)$. Our aim here is therefore to
construct such potentials with costs arbitrarily close to $\Aflat$.

We first construct a collapsing parabolic potential $q_*$ satisfying
$J(q_*)=1$ and $I(q_*)=\Aflat$. Since this potential becomes unbounded
near the terminal time, we then truncate and rescale it to obtain bounded
potentials with $J(q)>1$ and costs approaching $\Aflat$. The free starting
point and fixed endpoint in the path class below correspond to flat
initial data and observation at the origin.

Let
\[
\mathcal H=\{\gamma\in H^1([0,1];\R):\gamma(1)=0\}.
\]
Every element of $\mathcal H$ is identified with its continuous representative.
For a nonnegative potential $q$, set
\begin{equation}\label{eq:J}
J(q)=\inf_{\gamma\in\mathcal H}
\int_0^1\left[\frac12\dot\gamma(s)^2+q(s,\gamma(s))\right]\dd s,
\qquad
I(q)=\frac12\int_0^1\int_\R q(s,y)^2\dd y\dd s.
\end{equation}

Define
\begin{equation}\label{eq:mL}
m=\frac{\sqrt2}{\pi},\qquad L_0=\frac{2\sqrt2}{\pi}.
\end{equation}
We consider the positive solution of
\begin{equation}\label{eq:ellODE}
\ell''(s)=-\frac{2m}{\ell(s)^2},
\qquad \ell(0)=L_0,\quad \ell'(0)=0.
\end{equation}
This equation and its explicit integration appear in
Kolokolov--Korshunov~\cite[Section IV]{KK}. For completeness, we establish
existence, uniqueness, and the collapse time in the normalization used here.

\begin{lemma}\label{lem:ell-existence}
For the constants in~\eqref{eq:mL}, the initial-value
problem~\eqref{eq:ellODE} has a unique positive $C^2$ solution on
$[0,1)$. It is strictly decreasing for $s>0$ and extends continuously
to $s=1$ with $\ell(1)=0$. It satisfies
\begin{equation}\label{eq:ellenergy}
\ell'(s)^2=4m\left(\frac1{\ell(s)}-\frac1{L_0}\right).
\end{equation}
More precisely, the function
\begin{equation*}
\mathcal F(a)=\int_a^{L_0}
\frac{\dd z}{2\sqrt{m(1/z-1/L_0)}},\qquad 0<a\le L_0,
\end{equation*}
is a continuous, strictly decreasing bijection from $(0,L_0]$ onto
$[0,1)$, and $\ell(s)=\mathcal F^{-1}(s)$.
\end{lemma}

\begin{proof}
\emph{Step 1: local existence, uniqueness, and positivity.}
Writing $v=\ell'$, we express~\eqref{eq:ellODE} as the first-order system
\[
(\ell,v)'=(v,-2m/\ell^2),\qquad (\ell(0),v(0))=(L_0,0).
\]
The vector field is smooth on $(0,\infty)\times\R$, so the
Picard--Lindel\"of theorem~\cite[Theorem~2.2]{Teschl12} gives a unique
local solution, with $\ell\in C^2$. Since $\ell(0)=L_0>0$,
continuity ensures that $\ell$ remains positive on a sufficiently small
interval $[0,h]$.

\emph{Step 2: energy and separation of variables.}
On any interval where this solution is positive, $\ell''<0$ and
$\ell'(0)=0$, so $\ell'(s)<0$ and $\ell(s)<L_0$ for $s>0$.
Differentiation shows that
\[
\frac{\dd}{\dd s}
\left(\frac12\ell'(s)^2-\frac{2m}{\ell(s)}\right)
=\ell'(s)\left(\ell''(s)+\frac{2m}{\ell(s)^2}\right)=0.
\]
Evaluating the constant at zero gives~\eqref{eq:ellenergy}.
Strict decrease selects its negative square-root branch:
\begin{equation}\label{eq:ell-negative-branch}
\ell'=-2\sqrt{m(1/\ell-1/L_0)},\qquad s>0.
\end{equation}
To justify separation at the initial endpoint, first fix
$0<\varepsilon<s$ in the local existence interval. The denominator
below is then strictly positive. Integration and the substitution
$z=\ell(r)$ give
\begin{align*}
s-\varepsilon
&=-\int_\varepsilon^s
\frac{\ell'(r)}{2\sqrt{m(1/\ell(r)-1/L_0)}}\dd r
=\int_{\ell(s)}^{\ell(\varepsilon)}
\frac{\dd z}{2\sqrt{m(1/z-1/L_0)}}.
\end{align*}
Letting $\varepsilon\downarrow0$ therefore proves
\begin{equation}\label{eq:ell-separation}
s=\mathcal F(\ell(s)).
\end{equation}

\emph{Step 3: invert the time map to obtain the global positive solution.}
The integrand defining $\mathcal F$ is positive on $(0,L_0)$ and
integrable at both endpoints; near zero it is asymptotic to
$\sqrt z/(2\sqrt m)$. Hence $\mathcal F$ is continuous on $(0,L_0]$,
strictly decreasing, and satisfies $\mathcal F(L_0)=0$. Its other endpoint
value is
\begin{equation*}
\int_0^{L_0}\frac{\dd z}{2\sqrt{m(1/z-1/L_0)}}
=\frac{L_0^{3/2}}{2\sqrt m}
\int_0^1\sqrt{\frac v{1-v}}\dd v
=\frac{\pi L_0^{3/2}}{4\sqrt m}=1,
\end{equation*}
where the second equality uses
$\int_0^1\sqrt{v/(1-v)}\dd v=\pi/2$, and the last equality follows
from the values of $m$ and $L_0$ in~\eqref{eq:mL}.
Consequently $\mathcal F$ maps $(0,L_0]$ bijectively onto $[0,1)$.
Its inverse defines a positive continuous function $\ell$ throughout
$[0,1)$, agreeing with the local solution by~\eqref{eq:ell-separation}.
For $0<s<1$, the inverse function theorem applies because
\[
\mathcal F'(a)=-\frac{1}{2\sqrt{m(1/a-1/L_0)}}\ne0,
\qquad 0<a<L_0.
\]
It gives~\eqref{eq:ell-negative-branch} on all of $(0,1)$.
Differentiating that identity gives
\[
\ell''(s)
=\frac{\sqrt m\,\ell'(s)}
{\ell(s)^2\sqrt{1/\ell(s)-1/L_0}}
=-\frac{2m}{\ell(s)^2}.
\]
At $s=0$ the inverse already agrees with the local $C^2$ solution,
so it has the required initial regularity and derivative as well.
Finally, $\ell(s)\downarrow0$ as $s\uparrow1$. Indeed, a positive
limiting value $a_*>0$ would imply, by continuity,
$1=\mathcal F(a_*)<1$, a contradiction. We therefore extend it
continuously by $\ell(1)=0$; the differential equation is asserted
only for $s<1$.

\emph{Step 4: uniqueness on the entire interval.}
If $\widetilde\ell$ is another positive $C^2$ solution with the same
initial conditions, the energy and strict-decrease arguments above apply
to it on every compact interval $[0,b]\subset[0,1)$. The same separation
argument yields $\mathcal F(\widetilde\ell(s))=s$.
Injectivity of $\mathcal F$ then gives
$\widetilde\ell(s)=\mathcal F^{-1}(s)=\ell(s)$ for every $s<1$.
\end{proof}


We henceforth use the solution from Lemma~\ref{lem:ell-existence}. The following lemma ensures that $\ell$
 has square-integrable derivative on $(0,1)$ and hence belongs to $\mathcal{H}$.

\begin{lemma} \label{lem:ell}
It holds that
\begin{equation}\label{eq:ell-integrals}
\int_0^1\frac{\dd s}{\ell(s)}
=\frac1m,
\qquad
\int_0^1\ell'(s)^2\dd s=2.
\end{equation}
\end{lemma}
\begin{proof}
Using~\eqref{eq:ell-negative-branch} and change of variable
 $z=\ell(s)$ gives
\begin{align*}
\int_0^1\frac{\dd s}{\ell(s)}
&=\int_0^{L_0}\frac{\dd z}
{2\sqrt m\,z\sqrt{1/z-1/L_0}}
=\frac{\sqrt{L_0}}{2\sqrt m}
\int_0^{L_0}\frac{\dd z}{\sqrt z\sqrt{L_0-z}}\\
&=\frac{\sqrt{L_0}}{2\sqrt m}
\int_0^1\frac{\dd v}{\sqrt{v(1-v)}}
=\frac{\pi\sqrt{L_0}}{2\sqrt m},
\end{align*}
where the last equality holds by the fact
$
\int_0^1\frac{\dd v}{\sqrt{v(1-v)}}
=\pi.
$
The constants in~\eqref{eq:mL} satisfy $mL_0=4/\pi^2$, whence
\[
m\frac{\pi\sqrt{L_0}}{2\sqrt m}
=\frac{\pi\sqrt{mL_0}}2=1.
\]
This proves the first equality in~\eqref{eq:ell-integrals}.
The second equality follows immediately from~\eqref{eq:ellenergy} and the first equality. 
\end{proof}

The $2/3$-power collapse law appears in
Kolokolov--Korshunov~\cite[(26)]{KK}. We give a direct proof,
including the logarithmic-derivative asymptotic needed below.

\begin{lemma}\label{lem:ell-collapse}
The solution of Lemma~\ref{lem:ell-existence} satisfies, as $s\uparrow1$,
\begin{equation}\label{eq:ell-asymptotic}
\ell(s)\sim(3\sqrt m)^{2/3}(1-s)^{2/3},
\qquad
\frac{\ell'(s)}{\ell(s)}\sim-\frac{2}{3(1-s)}.
\end{equation}
Here $f(s)\sim g(s)$ means $f(s)/g(s)\to1$.
\end{lemma}

\begin{proof}
We rewrite the  identity
\eqref{eq:ell-negative-branch} as
\begin{align}\label{eq:ell}
\ell'(s)=-2\sqrt m\,\ell(s)^{-1/2}
\sqrt{1-\frac{\ell(s)}{L_0}}.
\end{align}
Since $\ell(s)>0$ for $s<1$, the chain rule gives
\[
\frac{\dd}{\dd s}\ell(s)^{3/2}
=\frac32\sqrt{\ell(s)}\,\ell'(s)
=-3\sqrt m\sqrt{1-\frac{\ell(s)}{L_0}}.
\]
For $s<b<1$, integrate this equality over $[s,b]$ and rearrange:
\[
\ell(s)^{3/2}-\ell(b)^{3/2}
=3\sqrt m\int_s^b\sqrt{1-\frac{\ell(r)}{L_0}}\dd r.
\]
As $b\uparrow1$, continuity at collapse gives $\ell(b)\to0$.
The integrand lies between zero and one, so bounded convergence gives the formula
\begin{equation}\label{eq:ell-collapse-integral}
\ell(s)^{3/2}
=3\sqrt m\int_s^1\sqrt{1-\frac{\ell(r)}{L_0}}\dd r.
\end{equation}
To evaluate the integral, use monotonicity of $\ell$: for
$s\le r<1$,
\[
\sqrt{1-\frac{\ell(s)}{L_0}}
\le\sqrt{1-\frac{\ell(r)}{L_0}}\le1.
\]
Divide~\eqref{eq:ell-collapse-integral} by $1-s$ to obtain
\[
3\sqrt m\sqrt{1-\frac{\ell(s)}{L_0}}
\le\frac{\ell(s)^{3/2}}{1-s}\le3\sqrt m.
\]
Both outer terms tend to $3\sqrt m$ as $s\uparrow1$, because
$\ell(s)\to0$. It therefore yields
\[
\frac{\ell(s)^{3/2}}{1-s}\longrightarrow3\sqrt m,
\]
which proves the first asymptotic in
\eqref{eq:ell-asymptotic}.

For the second asymptotic in
\eqref{eq:ell-asymptotic}, divide both sides of \eqref{eq:ell} by $\ell(s)$ and multiply by $1-s$:
\[
(1-s)\frac{\ell'(s)}{\ell(s)}
=-2\sqrt m\,\frac{1-s}{\ell(s)^{3/2}}
\sqrt{1-\frac{\ell(s)}{L_0}}
\longrightarrow-2\sqrt m\,\frac{1}{3\sqrt m}
=-\frac23.
\]
This completes the proof.
\end{proof}

Set, for $0\le s<1$,
\begin{equation}\label{eq:qstar}
q_*(s,y)=\frac m{\ell(s)}
\left(1-\frac{y^2}{\ell(s)^2}\right)_+,
\end{equation}
and assign an arbitrary value, say zero, at $s=1$. That time slice has no
effect on any integral below. The profile~\eqref{eq:qstar} is the collapsing
parabolic potential occurring in optimal-fluctuation theory~\cite{KK,MKV}. The profile is motivated by a formal optimality argument: a family of contracting minimizing paths suggests a quadratic spatial profile, while conservation of their multiplier weights determines the inverse-width amplitude. Appendix A gives a formal motivation for this construction.

We first give a direct verification, in our normalization, of the action
identities for this known collapsing profile; see also
Kolokolov--Korshunov~\cite[Section V]{KK}. We then establish the bounded
approximation in Lemma~\ref{lem:truncation} needed for the change-of-measure argument.

\begin{proposition}\label{prop:qstar}
The potential $q_*$ satisfies
\begin{equation}\label{eq:qstar-values}
J(q_*)=1,\qquad I(q_*)=\Aflat.
\end{equation}
Every path $\gamma_z(s)=z\ell(s)$, $|z|\le1$, has cost exactly one in
the definition of $J(q_*)$.
\end{proposition}

\begin{proof}
Put $a(s)=\ell'(s)/\ell(s)$ for $s<1$. Equation~\eqref{eq:ellODE} gives
\[
a'(s)+a(s)^2=-\frac{2m}{\ell(s)^3},\qquad a(0)=0.
\]
The positive-part definition implies the global inequality
\begin{align}\label{eq:qbelow}
q_*(s,y)\ge\frac m{\ell(s)}-\frac{my^2}{\ell(s)^3},
\end{align}
including points outside the support of $q_*$. 	Let $\gamma\in\mathcal H$
and $b<1$.  Integration by parts  gives
\[
\frac12\int_0^b(\dot\gamma-a\gamma)^2\dd s
=\frac12\int_0^b\dot\gamma^2\dd s
-\frac12[a\gamma^2]_0^b
+\frac12\int_0^b(a'+a^2)\gamma^2\dd s.
\]
Substitute $a'+a^2=-2m/\ell^3$ and rearrange to obtain
\[
\int_0^b\left(\frac12\dot\gamma^2-
\frac{m\gamma^2}{\ell^3}\right)\dd s
=\frac12\int_0^b(\dot\gamma-a\gamma)^2\dd s
+\frac12[a\gamma^2]_0^b.
\]
The initial boundary contribution is zero because $a(0)=0$, regardless
of the free value $\gamma(0)$. Adding $m\int_0^b\ell^{-1}$ and applying
the global lower bound on $q_*$ in \eqref{eq:qbelow} gives
\begin{equation}\label{eq:completion}
\begin{split}
\int_0^b\left[\frac12\dot\gamma^2+q_*(s,\gamma(s))\right]\dd s
\ge{}&m\int_0^b\frac{\dd s}{\ell(s)}
+\frac12\int_0^b(\dot\gamma-a\gamma)^2\dd s
+\frac12a(b)\gamma(b)^2.
\end{split}
\end{equation}
Since $\gamma(1)=0$, Cauchy--Schwarz's inequality gives
\begin{equation*}
\frac{\gamma(b)^2}{1-b}
\le\int_b^1\dot\gamma(s)^2\dd s\longrightarrow0.
\end{equation*}
By~\eqref{eq:ell-asymptotic}, $|a(b)|(1-b)$ is bounded near $1$.
The boundary term $a(b)\gamma(b)^2$ therefore tends to zero as $b\uparrow1$. Discard the nonnegative square
in~\eqref{eq:completion} and let $b\uparrow1$. The left side increases to
the full cost, since its integrand is nonnegative. By~\eqref{eq:ell-integrals},
that cost is at least one. This proves $J(q_*)\ge1$.

For $|z|\le1$, the path $\gamma_z=z\ell$ belongs to $\mathcal H$ by
\eqref{eq:ell-integrals}. In addition, \eqref{eq:ell-integrals} ensures that its kinetic cost is $z^2$ and its potential cost
is $1-z^2$, so its total cost is one. Hence $J(q_*)=1$.

For the Gaussian cost $I(q_*)$, substitute $y=\ell(s)z$ and use
$\int_{-1}^1(1-z^2)^2\dd z=16/15$. It follows that
\[
I(q_*)=\frac{8m^2}{15}\int_0^1\frac{\dd s}{\ell(s)}
=\frac{8m}{15}=\Aflat,
\]
where the second equality holds by the first equality in \eqref{eq:ell-integrals}. The proof of Proposition \ref{prop:qstar}
is complete. 
\end{proof}


We introduce the truncated collapsing potential. 
For $0<\delta<1$, define
\begin{equation*}
q_\delta(s,y)=q_*(s,y)\1_{\{s\le1-\delta\}}.
\end{equation*}
Each $q_\delta$ is bounded, nonnegative, supported in
$[0,1-\delta]\times[-L_0,L_0]$, and uniformly Lipschitz in $y$.
Writing $\ell_\delta=\ell(1-\delta)>0$, then we have the following bounds 
\begin{equation}\label{eq:cutoff-bounds}
\|q_\delta\|_\infty\le\frac m{\ell_\delta},
\qquad
|q_\delta(s,y)-q_\delta(s,z)|
\le\frac{2m}{\ell_\delta^2}|y-z|.
\end{equation}

\begin{lemma}\label{lem:truncation}
As $\delta\downarrow0$,
\begin{equation}\label{eq:truncation}
J(q_\delta)\uparrow1,\qquad I(q_\delta)\uparrow\Aflat.
\end{equation}
Moreover, for $\lambda>0$, define
\begin{equation}\label{eq:qscale}
q_{\lambda,\delta}(s,y)
=\lambda q_\delta(s,y/\sqrt\lambda).
\end{equation}
Then
\begin{equation}\label{eq:qscaled-values}
J(q_{\lambda,\delta})=\lambda J(q_\delta),\qquad
I(q_{\lambda,\delta})=\lambda^{5/2}I(q_\delta).
\end{equation}
\end{lemma}

\begin{proof}
The second convergence in \eqref{eq:truncation} follows by monotone convergence and \eqref{eq:qstar-values}. 
To prove the first convergence in \eqref{eq:truncation}, we observe that $J(q_\delta)$
 increases as $\delta$ decreases and is bounded above by one.
Let $\delta_n\downarrow0$ and write
$c=\lim_n J(q_{\delta_n})\le1$. Choose paths $\gamma_n\in\mathcal H$
whose costs are at most $J(q_{\delta_n})+1/n$. Since $q_{\delta_n}\ge0$
and $J(q_{\delta_n})\le1$, their kinetic energies satisfy
\[
\frac12\|\dot\gamma_n\|_2^2
\le J(q_{\delta_n})+\frac1n\le2.
\]
Thus $\|\dot\gamma_n\|_2\le 2$ for all $n\ge1$.

We show that $(\gamma_n)_{n\geq1}$ has a uniformly convergent subsequence whose limit is in $\mathcal{H}$. 
First, since $\gamma_n$ is represented by an absolutely continuous function,
and $\gamma_n(1)=0$, we can write
\[
\gamma_n(s)=-\int_s^1\dot\gamma_n(r)\dd r.
\]
Cauchy--Schwarz's inequality gives, for every $s\in[0,1]$,
\[
|\gamma_n(s)|\le\sqrt{1-s}\,\|\dot\gamma_n\|_2\le 2.
\]
Similarly, for $r,s\in[0,1]$,
\[
|\gamma_n(s)-\gamma_n(r)|
\le\int_{\min(r,s)}^{\max(r,s)}|\dot\gamma_n(v)|\dd v
\le 2|s-r|^{1/2}.
\]
Hence the paths are uniformly bounded and equicontinuous on the compact
interval $[0,1]$. Arzel\`a--Ascoli supplies a subsequence converging
uniformly to a continuous function $\gamma$. In particular,
$\gamma(1)=\lim_n\gamma_n(1)=0$. We retain the index $n$ for this
subsequence. 

We proceed to prove $\gamma\in \mathcal{H}$. Note
that a bounded sequence in a Hilbert space has a
weakly convergent subsequence (see \cite[Exercise 8.14]{EW17}).  Thus, $(\dot{\gamma}_n)_{n\geq1}$
has a weakly convergent subsequence and we denote the limit by $g$. Again, we retain the index $n$ for this
subsequence. 
For each fixed $s\in[0,1]$, the function $\1_{[s,1]}$ belongs to
$L^2([0,1])$. Weak convergence therefore gives
\[
\int_s^1\dot{\gamma}_n(r)\dd r\longrightarrow\int_s^1g(r)\dd r.
\]
Combining this with uniform convergence of the paths and their endpoint
representation yields
\[
\gamma(s)=\lim_n\gamma_n(s)
=-\lim_n\int_s^1\dot{\gamma}_n(r)\dd r
=-\int_s^1g(r)\dd r.
\]
Since $g\in L^2\subset L^1$ on this finite interval, this representation
shows that $\gamma$ is absolutely continuous and has derivative $g$
almost everywhere.  Together with $\gamma(1)=0$, this proves
$\gamma\in\mathcal H$. We have thus obtained, along the same
subsequence,
\[
\gamma_n\longrightarrow\gamma\quad\text{uniformly on }[0,1],
\qquad
\dot\gamma_n\rightharpoonup\dot\gamma\quad\text{in }L^2([0,1]).
\]

We now pass to the cost limit at a fixed cutoff.
Fix $k$ and write
\[
K_n=\frac12\int_0^1|\dot\gamma_n(s)|^2\dd s,
\qquad
V_{k,n}=\int_0^1q_{\delta_k}(s,\gamma_n(s))\dd s,
\qquad
V_k=\int_0^1q_{\delta_k}(s,\gamma(s))\dd s.
\]
Because $\delta_n\downarrow0$, the controls satisfy
$q_{\delta_k}\le q_{\delta_n}$ for $n\ge k$. The near-minimizing
property of $\gamma_n$ therefore gives
\[
K_n+V_{k,n}
\le\int_0^1\left[\frac12|\dot\gamma_n(s)|^2+
q_{\delta_n}(s,\gamma_n(s))\right]\dd s
\le J(q_{\delta_n})+\frac1n.
\]
The right-hand side converges to $c$. Thus
\[
\limsup_{n\to\infty}(K_n+V_{k,n})\le c.
\]
Here and below the limiting statements are along the extracted
subsequence. Its original indices tend to infinity, so both
$J(q_{\delta_n})\to c$ and the vanishing near-minimization error are
preserved by the extraction.

We now treat the two terms in the cost separately. 
First, the Hilbert-space identity
\[
\|\dot\gamma_n\|_2^2
=\|\dot\gamma\|_2^2
+2\langle\dot\gamma,\dot\gamma_n-\dot\gamma\rangle
+\|\dot\gamma_n-\dot\gamma\|_2^2
\]
has a middle term tending to zero by weak convergence and a last term
that is nonnegative.
 Taking a liminf gives
 \[
K:=\frac12\|\dot\gamma\|_2^2
\le\liminf_{n\to\infty}K_n.
\]
For the potential term, the cutoff $k$ is fixed, so the spatial
Lipschitz constant $D_k=2m/\ell(1-\delta_k)^2$ is finite. Using \eqref{eq:cutoff-bounds} and uniform
convergence of the paths, it follows that
\[
|V_{k,n}-V_k|
\le\int_0^1D_k|\gamma_n(s)-\gamma(s)|\dd s
\le D_k\|\gamma_n-\gamma\|_\infty\longrightarrow0.
\]
The preceding estimates combine to yield
\begin{align*}
&\int_0^1\left[\frac12|\dot\gamma(s)|^2+
q_{\delta_k}(s,\gamma(s))\right]\dd s\\
&\qquad\qquad\qquad =K+V_k
\le\liminf_{n\to\infty}(K_n+V_{k,n})
 \le\limsup_{n\to\infty}(K_n+V_{k,n})\le c.
\end{align*}
Let $k\to\infty$ and apply monotone convergence. It implies that the full $q_*$ cost of
$\gamma$ is at most $c$, whereas Proposition~\ref{prop:qstar} says that
every such path has cost at least one. Hence $c=1$. This proves the first
assertion in \eqref{eq:truncation} for arbitrary $\delta\downarrow0$ by monotonicity.

It remains to prove \eqref{eq:qscaled-values}. Set $\gamma=\sqrt\lambda\,\eta$ in the variational problem;
the map $\eta\mapsto\sqrt\lambda\,\eta$ is a bijection of
$\mathcal H$ onto itself, and
\[
\int_0^1\left[\frac12\dot\gamma^2+
q_{\lambda,\delta}(s,\gamma(s))\right]\dd s
=\lambda\int_0^1\left[\frac12\dot\eta^2+
q_\delta(s,\eta(s))\right]\dd s.
\]
Taking infima proves the formula for $J$. For $I$, substitute
$y=\sqrt\lambda z$ to obtain
\[
I(q_{\lambda,\delta})
=\frac12\lambda^2\sqrt\lambda
\int_0^1\int_\R q_\delta(s,z)^2\dd z\dd s
=\lambda^{5/2}I(q_\delta).
\]

The proof of Lemma \ref{lem:truncation} is complete. 
\end{proof}

\section{The sharp  lower bound on left-tail probability}\label{sec:lower}

We now use the bounded potentials constructed in Section~\ref{sec:control}
to prove the sharp probability lower bound. 
The following lemma combines a Gaussian change of measure with a
Feynman--Kac/Varadhan argument analogous to
Lin--Tsai~\cite[Lemma 4.2]{LT}. We include the details for flat initial
data and the bounded controls used here.

For probability measures $\Qq\ll\Pp$, we write
\[
\Ent(\Qq\mid\Pp)
=\E_{\Qq}\!\left[\log\frac{\dd\Qq}{\dd\Pp}\right]
\]
for the relative entropy of $\Qq$ with respect to $\Pp$.

\begin{lemma}\label{lem:first-moment}
Fix $t>0$ and a bounded, nonnegative Borel potential $q$ on $[0,1]\times\R$
with finite $I(q)$, uniformly Lipschitz in its spatial variable. For $R>0$, let
\begin{equation}\label{eq:fR}
f_R(s,x)=-\frac Rt\,
q\left(\frac st,\frac{x}{\sqrt{tR}}\right),\qquad 0\le s\le t.
\end{equation}
Define a probability measure $\Qq_R$ on the noise up to time $t$ by
\begin{equation}\label{eq:CM}
\frac{\dd\Qq_R}{\dd\Pp}
=\exp\left(W(f_R)-\frac12\|f_R\|_2^2\right).
\end{equation}
Then
\begin{equation}\label{eq:entropy}
\Ent(\Qq_R\mid\Pp)
=\frac12\|f_R\|_2^2
=\frac{R^{5/2}}{\sqrt t}I(q),
\end{equation}
and
\begin{equation}\label{eq:first-moment-limit}
\lim_{R\to\infty}\frac1R
\log\E_{\Qq_R}u(t,0)=-J(q).
\end{equation}
\end{lemma}

\begin{proof}
We first prove \eqref{eq:entropy}.
The change of variables $s=t\sigma$,
$x=\sqrt{tR}\,y$ gives
\begin{align*}
\frac12\|f_R\|_2^2
&=\frac12\frac{R^2}{t^2}
\int_0^t\int_\R
q\left(\frac st,\frac{x}{\sqrt{tR}}\right)^2\dd x\dd s\\
&=\frac12\frac{R^2}{t^2}\,t\sqrt{tR}
\int_0^1\int_\R q(\sigma,y)^2\dd y\dd\sigma
=\frac{R^{5/2}}{\sqrt t}I(q),
\end{align*}
which proves the second equality in \eqref{eq:entropy}.
In particular $f_R\in L^2$. Since $W(f_R)$ is a centered Gaussian
variable with variance $\|f_R\|_2^2$, the density $D_R$ in
\eqref{eq:CM} has expectation one, is strictly positive, and satisfies
\begin{align}\label{eq:DR}
\E_{\Pp}D_R^a
=\exp\left[\frac{a^2-a}{2}\|f_R\|_2^2\right],
\qquad a\in\R.
\end{align}
Thus $\Qq_R$ and $\Pp$ are equivalent on this time horizon.
Moreover, for each deterministic test function $\varphi$, the joint Gaussian
exponential formula gives
\[
\E_{\Qq_R}e^{iW(\varphi)}
=\exp\left[i\langle f_R,\varphi\rangle
-\frac12\|\varphi\|_2^2\right].
\]
Applying this to linear combinations of test functions proves that
$\widetilde W(\varphi)=W(\varphi)-\langle f_R,\varphi\rangle$
is centered white noise under $\Qq_R$. 

The logarithm of the density is
$\log D_R=W(f_R)-\|f_R\|_2^2/2$. The same Gaussian calculation gives
$\E_{\Qq_R}W(f_R)=\|f_R\|_2^2$, so
\[
\Ent(\Qq_R\mid\Pp)=\E_{\Qq_R}\log D_R
=\frac12\|f_R\|_2^2.
\]
This proves the first equality in \eqref{eq:entropy}.

We proceed to prove \eqref{eq:first-moment-limit}.
Recall that we have the standard  moment bound
$C_{4,t}=\sup_{0\le s\le t,\,x\in\R}\E_{\Pp}|u(s,x)|^4<\infty$  for stochastic heat equation with flat initial data;
see \cite{Walsh, DS26}.
Using H\"older's inequality and \eqref{eq:DR} with $a=2$, it gives for this fixed $R$,
\begin{equation}\label{eq:tilted-moment}
\sup_{0\le s\le t,\,x\in\R}\E_{\Qq_R}|u(s,x)|^2
\le C_{4,t}^{1/2}\exp(\|f_R\|_2^2/2)<\infty.
\end{equation}
Recall the mild equation \eqref{eq:mild} for the solution $u$. 
We replace $W$ by 
$\widetilde W+f_R\dd s\dd x$ in the stochastic integral of \eqref{eq:mild}. This replacement can be justified first for simple predictable processes and then for square-integrable predictable processes by approximation.  It follows that
\begin{equation}\label{eq:shifted-mild}
\begin{split}
u(s,x)=1
&+\int_0^s\int_\R p_{s-r}(x-y)f_R(r,y)u(r,y)\dd y\dd r\\
&+\int_0^s\int_\R p_{s-r}(x-y)u(r,y)
\widetilde W(\dd r,\dd y).
\end{split}
\end{equation}
Equivalently, the same solution $u$, viewed under $\Qq_R$, solves
\begin{equation*}
\partial_su=\frac12\partial_{xx}u+f_Ru+u\widetilde\xi,
\qquad u(0,x)=1.
\end{equation*}
The stochastic integral in~\eqref{eq:shifted-mild} has finite second moment by \eqref{eq:tilted-moment} and it has mean zero. 
For the deterministic drift term, integrability follows from
$\|f_R\|_\infty\le R\|q\|_\infty/t$ and \eqref{eq:tilted-moment}.
Denote $v_R(s,x)=\E_{\Qq_R}u(s,x)$. We can take expectations and use Fubini's theorem to obtain
\begin{equation*}
v_R(s,x)=1+\int_0^s\int_\R
p_{s-r}(x-y)f_R(r,y)v_R(r,y)\dd y\dd r,
\end{equation*}
which means that $v_R$  is a bounded  solution of
\[
\partial_sv_R=\frac12\partial_{xx}v_R+f_Rv_R,
\qquad v_R(0,x)=1.
\]

By the well-known
Feynman--Kac representation (see \cite[Theorem 2.2]{Freidlin}), we have
\[
v_R(s,x)=\E_B\exp\left[\int_0^s
f_R(s-r,x+B_r)\dd r\right],
\]
where  $B$ is a standard Brownian motion.
 Since $f_R\le0$, it gives $0<v_R\le1$.
At $(t,0)$, we substitute~\eqref{eq:fR} and then change variables
$r=t(1-s)$ to obtain
\begin{equation}\label{eq:FK}
v_R(t,0)=\E_B\exp\left[-R\int_0^1
q\left(s,\frac{B_{t(1-s)}}{\sqrt{tR}}\right)\dd s\right].
\end{equation}
By Brownian scaling, $\beta_s=t^{-1/2}B_{ts}$, $0\le s\le1$, is a
standard Brownian motion on $[0,1]$, and
$B_{t(1-s)}/\sqrt{tR}=\beta_{1-s}/\sqrt R$.
Schilder's theorem (see \cite{Schilder} or \cite[Theorem 5.2.3]{DZ})  gives an LDP for $\beta/\sqrt{R}$ as
$R\to\infty$, on the space $C_0([0,1])$, with good rate function
\[
\mathcal I(b)=
\begin{cases}
\frac12\int_0^1\dot b(s)^2\dd s,&b\in H^1,\ b(0)=0,\\
+\infty,&\text{otherwise}.
\end{cases}
\]
Define 
$$\Phi(b)=\int_0^1q(s,b(1-s))\dd s, \quad b\in C_0[0,1].$$
The functional $\Phi$ is bounded because $q$ is. Moreover, $\Phi$ is
continuous. To see this,  let $D$ be  the uniform Lipschitz constant in the spatial variable of $q$. Then we have
\[
|\Phi(b)-\Phi(\widetilde b)|
\le\int_0^1D|b(1-s)-\widetilde b(1-s)|\dd s
\le D\|b-\widetilde b\|_\infty.
\]
We apply Varadhan’s integral lemma (see \cite[Theorem 4.3.1]{DZ})
to~\eqref{eq:FK} to get
\[
\lim_{R\to\infty}\frac1R\log v_R(t,0)
=-\inf_{b\in C_0([0,1])}\{\mathcal I(b)+\Phi(b)\}.
\]
Time reversal $\gamma(s)=b(1-s)$ is a bijection between finite-rate paths
$b\in H^1$ with $b(0)=0$ and $\mathcal H$. Its weak derivative is
$\dot\gamma(s)=-\dot b(1-s)$ almost everywhere, so
\[
\int_0^1\dot\gamma(s)^2\dd s=\int_0^1\dot b(s)^2\dd s,
\qquad
\Phi(b)=\int_0^1q(s,\gamma(s))\dd s.
\]
This makes the infimum exactly $J(q)$. This completes the proof of
\eqref{eq:first-moment-limit}.
\end{proof}

To turn the first-moment estimate~\eqref{eq:first-moment-limit} into a
lower bound on $\Pp(h(t,0)<-R)$, we use the following entropy inequality
to transfer probability estimates from $\Qq_R$ to $\Pp$. It follows
from the data-processing inequality
(see \cite[Exercise~14.10]{LS20}). We include a proof for the reader's
convenience.

\begin{lemma}\label{lem:event-entropy}
If $\Qq\ll\Pp$, $\Ent(\Qq\mid\Pp)<\infty$, and $E$ is an event with
$\alpha=\Qq(E)>0$ and $p=\Pp(E)$, then
\begin{equation}\label{eq:event-entropy}
\log p\ge-\frac{\Ent(\Qq\mid\Pp)+\log2}{\alpha}.
\end{equation}
\end{lemma}

\begin{proof}
Since $\Qq\ll\Pp$ and $\alpha>0$, necessarily $p>0$.
If $p=1$, the desired inequality is immediate. Suppose $0<p<1$ and
write $D=\dd\Qq/\dd\Pp$. By definition,
\[
\Ent(\Qq\mid\Pp)=\E_{\Pp}[D\log D].
\]
Here and below $0\log0=0$.  The function
$\phi(z)=z\log z$, extended continuously to $z=0$, is convex on
$[0,\infty)$, since $\phi''(z)=1/z>0$ for $z>0$.
Conditional Jensen's inequality  yields
\[
\E_{\Pp}[D\log D\mid E]
\ge \phi\bigl(\E_{\Pp}[D\mid E]\bigr)
=\frac\alpha p\log\frac\alpha p,
\]
where the last equality holds because
$
\E_{\Pp}[D\mid E]
=\E_{\Pp}[D\mathbf1_E]/\Pp(E)
=\Qq(E)/\Pp(E)=\frac\alpha p.
$
Likewise,
\[
\E_{\Pp}[D\mid E^c]
=\frac{\E_{\Pp}[D\mathbf1_{E^c}]}{1-p}
=\frac{1-\alpha}{1-p},
\]
and conditional Jensen's inequality gives
\[
\E_{\Pp}[D\log D|E^c]
\ge \frac{1-\alpha}{1-p}\log\frac{1-\alpha}{1-p}.
\]
Adding the contributions from $E$ and $E^c$
proves
\[
\Ent(\Qq\mid\Pp)
\ge\alpha\log\frac\alpha p
+(1-\alpha)\log\frac{1-\alpha}{1-p}.
\]
The right side is
\[
\alpha\log(1/p)+(1-\alpha)\log(1/(1-p))
+\alpha\log\alpha+(1-\alpha)\log(1-\alpha).
\]
The middle contribution with $1/(1-p)$ is nonnegative, and the last two
terms sum to at least $-\log2$: the binary entropy
$-\alpha\log\alpha-(1-\alpha)\log(1-\alpha)$ is maximized at
$\alpha=1/2$ with value $\log2$.
This proves \eqref{eq:event-entropy}.
\end{proof}

We are now ready to prove the sharp probability lower bound.

\begin{proposition}\label{prop:lower}
For each fixed $t>0$,
\[
\liminf_{R\to\infty}\frac{\sqrt t}{R^{5/2}}
\log\Pp(h(t,0)<-R)\ge-\Aflat.
\]
\end{proposition}

\begin{proof}
Fix $\lambda>1$. By Lemma~\ref{lem:truncation}, choose $\delta>0$ small
enough that $\lambda J(q_\delta)>1$. 
Let $q_{\lambda, \delta}$ be defined as in \eqref{eq:qscale} and use
$q=q_{\lambda,\delta}$ in Lemma~\ref{lem:first-moment}. Then by \eqref{eq:qscaled-values}, $J(q)=\lambda J(q_\delta)>1$. Choose
$c>0$ such that $J(q)>1+c$. By~\eqref{eq:first-moment-limit}, for all
sufficiently large $R$,
\[
\E_{\Qq_R}u(t,0)\le e^{-(1+c)R}.
\]
Since $u\ge0$, Markov's inequality gives
\[
\Qq_R(u(t,0)\ge e^{-R})
\le e^R\E_{\Qq_R}u(t,0)\le e^{-cR}.
\]
Thus, for $E_R=\{u(t,0)<e^{-R}\}$,
$\alpha_R=\Qq_R(E_R)\ge1-e^{-cR}\to1$. Combining
Lemmas~\ref{lem:first-moment} and~\ref{lem:event-entropy},
\[
\log\Pp(E_R)
\ge-\frac{R^{5/2}I(q)/\sqrt t+\log2}{\alpha_R}.
\]
Absolute continuity also shows that $\Pp(E_R)>0$ whenever
$\alpha_R>0$, so the logarithm in this bound is finite for large $R$.
Multiply by $\sqrt t/R^{5/2}$. The resulting lower bound is
\[
-\frac{I(q)+\sqrt t\log2/R^{5/2}}{\alpha_R}
\longrightarrow-I(q),
\]
because $\alpha_R\to1$.  It follows that
\begin{equation*}
\liminf_{R\to\infty}\frac{\sqrt t}{R^{5/2}}\log\Pp(E_R) \geq -I(q)=-I(q_{\lambda, \delta})
=-\lambda^{5/2}I(q_\delta),
\end{equation*}
where the second equality holds by \eqref{eq:qscaled-values}.
In particular, since $I(q_\delta)\le\Aflat$ by \eqref{eq:truncation}, the left side is at least
$-\lambda^{5/2}\Aflat$. Send $\lambda\downarrow1$ to finish the proof of Proposition \ref{prop:lower}.
\end{proof}

\begin{proof}[Proof of Theorem~\ref{thm:left-tail}]
Propositions~\ref{prop:upper} and~\ref{prop:lower} prove Theorem~\ref{thm:left-tail}.  The result also holds with
non-strict inequality, since $u(t,x)$ has a probability density function; see \cite[Theorem 1.2]{CHN21}.
\end{proof}

\section{Proof of Theorem~\ref{thm:main}}\label{sec:consequences}

To obtain a lower bound on the spatial minimum, we first derive the following asymptotic on the left-tail probability for the minimum of the solution over a compact interval.

\begin{corollary}\label{cor:compact-minimum}
For every fixed $t>0$ and every nonempty compact interval $D\subset\R$,
\begin{equation}\label{eq:compact-minimum}
\lim_{R\to\infty}\frac{\sqrt t}{R^{5/2}}
\log\Pp\left(\log\min_{x\in D}u(t,x)\le-R\right)
=-\Aflat.
\end{equation}
The same conclusion holds with strict inequality. 
\end{corollary}

\begin{proof}
If $D$ is a singleton, the conclusion follows directly from
Theorem~\ref{thm:left-tail} and stationarity. We therefore suppose
$D=[a,b]$ with $\ell=b-a>0$. 
We use the increment estimate of Conus--Joseph--Khoshnevisan
\cite[(7.11)]{CJK13} to see that for every integer $k\ge2$,
\begin{equation*}
\E|u(t,x)-u(t,y)|^{2k}\le |x-y|^k\exp(C_tk^3),
\qquad x,y\in\R.
\end{equation*}
The constants are independent of the spatial points. The continuity
argument leading to \cite[(7.12)]{CJK13}, applied on an interval of
length $\delta$, gives the following short-interval version:
\begin{equation}\label{eq:compact-oscillation}
\E\bigl[\operatorname{osc}_I(u(t,\cdot))^{2k}\bigr]
\le\delta^k\exp(C_tk^3),
\qquad |I|=\delta\le1,\quad k\ge2,
\end{equation}
where $\operatorname{osc}_I(f)=\sup_{x,y\in I}|f(x)-f(y)|$.

Let $N_R=\lceil e^{R^2}\rceil$, $\delta_R=\ell/N_R$, and partition $D$
into the $N_R$ closed grid intervals $I_j$ of length $\delta_R$, with
endpoint set $G_R=\{a+j\delta_R:0\le j\le N_R\}$.
For sufficiently large $R$, $\delta_R\le1$.
If every $I_j$ has oscillation at most $e^{-R}$, a point attaining a
minimum at most $e^{-R}$ has a grid endpoint where $u(t,\cdot)\le2e^{-R}$.
Stationarity and a union bound therefore give
\begin{equation}\label{eq:compact-grid-bound}
\begin{split}
\Pp\left(\min_{x\in D}u(t,x)\le e^{-R}\right)
\le{}&(N_R+1)\Pp(u(t,0)\le2e^{-R})
+\sum_{j=1}^{N_R}\Pp\bigl(\operatorname{osc}_{I_j}(u(t,\cdot))>e^{-R}\bigr).
\end{split}
\end{equation}
By Markov's inequality and \eqref{eq:compact-oscillation}, the sum is at most
\[
\exp\left(\log N_R+C_tk^3+2kR+k\log\delta_R\right).
\]
Choose $k=\lfloor\eta R\rfloor$, with $\eta>0$ sufficiently small that
$C_t\eta^3<\eta$. Since $\log\delta_R=-R^2+O(1)$, this expression is at
most $e^{-c_tR^3}$ for all sufficiently large $R$, for some $c_t>0$.
Thus the continuity error is negligible on the $R^{5/2}$ scale.
Also $\log(N_R+1)=O(R^2)=o(R^{5/2})$, and the fixed threshold shift
$R\mapsto R-\log2$ preserves the limit in Theorem~\ref{thm:left-tail}.
Taking the scaled logarithmic limsup in~\eqref{eq:compact-grid-bound}
proves the upper bound in~\eqref{eq:compact-minimum}.

For the lower bound, fix $x_0\in D$ and use
\[
\Pp\left(\min_{x\in D}u(t,x)\le e^{-R}\right)
\ge\Pp(u(t,x_0)\le e^{-R}).
\]
Theorem~\ref{thm:left-tail} and stationarity finish the proof. For strict
inequality, the same one-point lower bound and the non-strict upper bound
give the identical limit.
\end{proof}

We now prove Theorem~\ref{thm:main} from the left-tail estimate,
adapting the sparse-sampling argument in \cite[Theorem~1.4]{Pu25}. In particular, we will use the association property of 
the solution to obtain an upper bound on the spatial minimum. We recall from Esary-Proschan-Walkup \cite{EPW67} that
a random vector $X:=(X_1\,,\ldots,X_m)$ is said to be associated if
	\begin{equation*}
		\operatorname{Cov}[h_1(X)\,,h_2(X)]\ge0,
	\end{equation*}
for every pair of functions $h_1,h_2:\R^m\to\R$
that are nondecreasing in every coordinate and satisfy $h_1(X),h_2(X)\in L^2(\Omega)$. A random field $\Phi=\{\Phi(x)\}_{x\in\R^d}$ is
	\emph{associated} if $(\Phi(x_1)\,,\ldots,\Phi(x_m))$ is associated
	for every $x_1,\ldots,x_m\in\R^d$.

\begin{proof}[Proof of Theorem~\ref{thm:main}]
Fix $t>0$ and put
\[
c_t=\frac{\Aflat}{\sqrt t},\qquad b_t=c_t^{-2/5},\qquad
M_N=-\log\min_{x\in[0,N]}u(t,x).
\]
Continuity and strict positivity make $M_N$ finite for finite $N$, and
$M_N$ is nondecreasing in $N$.

We first record the dependence estimates needed for sparse sampling.
The field $\{u(t,x):x\in\R\}$ is associated by
\cite[Theorem~A.4 and Example~A.6]{CKNP23}: the initial condition is
nonnegative, Dalang's condition holds for one-dimensional space-time
white noise, and $\sigma(u)=u\ge0$ satisfies the required sign condition.
The density representation and $L^2$ estimate in Hu--L\^e~\cite[(6.3)--(6.5)]{hule}
imply that the density
$f_t$ of $u(t,0)$ is bounded. Indeed, their representation has the form
$f_t(z)=\E[\1_{\{u(t,0)\ge z\}}G_t]$ with $G_t\in L^2(\Omega)$,
so $\sup_{z\in\R}f_t(z)\le\E|G_t|<\infty$. Their assumptions include
space-time white noise and initial data bounded above and below by positive
constants, as here. By stationarity the same density bound holds at
every spatial point. Taking the covariance of two mild equations and using the It\^o isometry
and stationarity yields, for $h\in\R$,
\begin{align*}
\operatorname{Cov}(u(t,0),u(t,h))
&=\int_0^t\int_\R p_{t-s}(z)p_{t-s}(h-z)
   \E u(s,z)^2\dd z\dd s\\
&=\int_0^t\E u(s,0)^2p_{2(t-s)}(h)\dd s
\le B_t\int_0^t\frac{e^{-h^2/(4r)}}{\sqrt{4\pi r}}\dd r
\le C_t e^{-h^2/(4t)}.
\end{align*}
where $B_t:=\sup_{0\le s\le t}\E u(s,0)^2<\infty$.
In particular all these covariances are nonnegative.
Moreover, by  \cite[(6.2.20)]{PR12} (see also \cite[Theorem 6.2.15]{PR12}), we have
\begin{equation*}
\begin{split}
0\le\operatorname{Cov}\bigl(\1_{\{u(t,x)\le a\}},
                              \1_{\{u(t,y)\le b\}}\bigr)
&\le C_t\bigl[\operatorname{Cov}(u(t,x),u(t,y))\bigr]^{1/3}\\
&\le C_t e^{-|x-y|^2/(12t)},\qquad a,b\in\R.
\end{split}
\end{equation*}

The associated-vector comparison in \cite[Lemma~2.1]{Pu25}, applied to
$(-u(t,x_j))_{j=1}^m$, consequently gives, for every $q\in\R$,
\begin{equation}\label{eq:sparse-comparison}
\begin{split}
\Pp\bigl(u(t,x_j)>q\text{ for all }1\le j\le m\bigr)
&\le \Pp(u(t,0)>q)^m
+C_t\sum_{1\le i<j\le m}e^{-|x_i-x_j|^2/(12t)}.
\end{split}
\end{equation}
Indeed, simultaneous sign reversal preserves association, and the
covariance of two upper-threshold indicators equals that of the
complementary lower-threshold indicators. The densities remove any
ambiguity between strict and non-strict thresholds.

\emph{Upper bound for $M_N$.}
For $b>b_t$, cover $[0,N]$ by $\lceil N\rceil$ unit intervals.
Stationarity, a union bound, and Corollary~\ref{cor:compact-minimum} give
\[
\Pp\bigl(M_N>b(\log N)^{2/5}\bigr)
\le \lceil N\rceil
\Pp\left(\min_{x\in[0,1]}u(t,x)<e^{-b(\log N)^{2/5}}\right)
=N^{1-c_tb^{5/2}+o(1)}.
\]
Since $c_tb^{5/2}>1$, these probabilities are summable along $N=2^n$.
Borel--Cantelli gives $M_{2^n}\le b(\log 2^n)^{2/5}$ eventually,
almost surely. For $2^n\le N\le2^{n+1}$, monotonicity gives
\[
\frac{M_N}{(\log N)^{2/5}}
\le b\left(\frac{n+1}{n}\right)^{2/5}
\]
eventually. Taking a countable sequence $b\downarrow b_t$ yields
$\limsup_{N\to\infty}M_N/(\log N)^{2/5}\le b_t$ almost surely.

\emph{Lower bound for $M_N$.}
Fix $0<b<b_t$ and choose $a$ with $c_tb^{5/2}<a<1$.
Set $m=\lfloor N^a\rfloor$, $x_j=jN/m$ for $1\le j\le m$, and
$q_N=e^{-b(\log N)^{2/5}}$. Theorem~\ref{thm:left-tail} gives
\[
p_N:=\Pp(u(t,0)\le q_N)=N^{-c_tb^{5/2}+o(1)}.
\]
The event $M_N<b(\log N)^{2/5}$ requires all sampled values to exceed
$q_N$. Since their pairwise distances are at least $N/m$,
\eqref{eq:sparse-comparison} gives
\begin{align*}
\Pp\bigl(M_N<b(\log N)^{2/5}\bigr)
&\le (1-p_N)^m+C_tm^2e^{-(N/m)^2/(12t)}\\
&\le e^{-mp_N}+C_tm^2e^{-(N/m)^2/(12t)}.
\end{align*}
Here $mp_N=N^{a-c_tb^{5/2}+o(1)}$ and $N/m\ge N^{1-a}$.
Both terms are summable along $N=2^n$, so Borel--Cantelli gives
$M_{2^n}\ge b(\log 2^n)^{2/5}$ eventually, almost surely.
For $2^n\le N\le2^{n+1}$, monotonicity now gives
\[
\frac{M_N}{(\log N)^{2/5}}
\ge b\left(\frac{n}{n+1}\right)^{2/5}
\]
eventually. Taking a countable sequence $b\uparrow b_t$ proves the
matching lower bound and hence~\eqref{eq:growing-minimum}.
\end{proof}

As a further application of the left-tail estimate in
Theorem~\ref{thm:left-tail}, we obtain the following negative-moment
asymptotic.

\begin{corollary}\label{cor:negative}
All negative moments of $u(t,0)$ are finite. As $p\to\infty$,
\begin{equation}\label{eq:negative-moments}
\log\E[u(t,0)^{-p}]
\sim \frac35\left(\frac{3\pi}{4\sqrt2}\right)^{2/3}
t^{1/3}p^{5/3}.
\end{equation}
\end{corollary}

\begin{proof}
Put $X=(-h(t,0))_+$ and $c_t=\Aflat/\sqrt t$.
Theorem~\ref{thm:left-tail} says that, for every $\epsilon\in(0,c_t)$ and all
sufficiently large $r$,
\[
e^{-(c_t+\epsilon)r^{5/2}}
\le\Pp(X>r)\le e^{-(c_t-\epsilon)r^{5/2}}.
\]
The upper bound and the identity
\[
\E e^{pX}=1+p\int_0^\infty e^{pr}\Pp(X>r)\dd r
\]
give finiteness for every $p>0$ and an upper bound for
$\E e^{-ph(t,0)}\le\E e^{pX}$.
For any $c>0$, write
\[
I_p=\int_0^\infty e^{pr-cr^{5/2}}\dd r.
\]
The substitution $r=p^{2/3}z$ balances the two terms in the exponent:
$pr=p^{5/3}z$ and $cr^{5/2}=cp^{5/3}z^{5/2}$. Hence
\[
I_p=p^{2/3}\int_0^\infty
\exp\bigl[p^{5/3}(z-cz^{5/2})\bigr]\dd z.
\]
The prefactor is negligible since
$p^{-5/3}\log(p^{2/3})\to0$. Set $f(z)=z-cz^{5/2}$.
Laplace's method gives
\[
\lim_{p\to\infty}p^{-5/3}\log I_p=\max_{z\ge0}f(z).
\]
To calculate this maximum, observe that
$
f'(z)=1-\frac{5c}{2}z^{3/2}
$
vanishes at $z_*=(2/(5c))^{2/3}$. The function increases before $z_*$
and decreases afterward. Since $cz_*^{5/2}=2z_*/5$, we obtain
\[
\lim_{p\to\infty}p^{-5/3}\log I_p
=f(z_*)=\frac35z_*
=\frac35\left(\frac{2}{5c}\right)^{2/3}.
\]
Contributions from a fixed
bounded interval of $r$ have logarithm $O(p)=o(p^{5/3})$.
These facts yield the desired upper bound with $c=c_t-\epsilon$.

For the lower bound, for every $r>0$,
\[
\E e^{-ph(t,0)}\ge e^{pr}\Pp(h(t,0)<-r).
\]
Choose $r=p^{2/3}(2/(5(c_t+\epsilon)))^{2/3}$ and use the tail lower
bound. Let $\epsilon\downarrow0$ in both bounds. The resulting constant
is $\frac35(2/(5\Aflat))^{2/3}t^{1/3}$, which equals the coefficient
in~\eqref{eq:negative-moments}.
\end{proof}

\begin{remark}
Corollary~\ref{cor:negative} complements the positive high-moment
asymptotic established by Chen~\cite[Proposition~3.3]{Che16}. In the
normalization of~\eqref{eq:she}, that result gives, for fixed $t>0$,
\[
\log\E[u(t,0)^p]\sim\frac{t}{24}p^3,
\qquad p\to\infty.
\]
Thus the positive and negative
exponential moments of $h(t,0)$ have different growth rates:
\[
\log\E e^{p h(t,0)}\sim\frac{t}{24}p^3,
\qquad
\log\E e^{-p h(t,0)}
\sim\frac35\left(\frac{3\pi}{4\sqrt2}\right)^{2/3}
t^{1/3}p^{5/3}.
\]
These powers correspond, through the Legendre transform, to the respective
right- and left-tail exponents $3/2$ and $5/2$ of the height.
\end{remark}

\begin{appendix}


\section{Motivation for the collapsing potential}

The collapsing parabolic profile defined in \eqref{eq:qstar} is known from optimal-fluctuation
theory~\cite{KK,MKV}. In this appendix,  we give a formal path-multiplier interpretation
that motivates this construction for our deterministic control problem. Its admissibility was established in
Proposition~\ref{prop:qstar}.

The reason to minimize the control cost is visible in the proof of
Proposition~\ref{prop:lower}. For a bounded nonnegative control $q$ satisfying
the assumptions of Lemma~\ref{lem:first-moment} and $J(q)>1$, the shifted
first-moment estimate and Markov's inequality give
\[
\Qq_R\bigl(h(t,0)<-R\bigr)\longrightarrow1.
\]
The event entropy inequality then yields
\[
\liminf_{R\to\infty}\frac{\sqrt t}{R^{5/2}}
\log\Pp\bigl(h(t,0)<-R\bigr)\ge-I(q).
\]
Thus a smaller value of $I(q)$ gives a larger, and hence stronger, lower
bound on the left-tail probability. The condition $J(q)>1$ is essential
in this argument: it ensures that the desired event becomes typical under
the tilted measure. Accordingly, we seek controls with $J(q)>1$ whose
costs are as small as possible. The candidate $q_*$ lies on the boundary
$J(q_*)=1$; its bounded truncations, strengthened by the scaling in
Lemma~\ref{lem:truncation}, satisfy the strict constraint and have costs
approaching $I(q_*)=\Aflat$.

The deterministic problem suggested by the Gaussian change of measure is
to minimize $I(q)$ subject to $J(q)\ge1$, with $I$ and $J$ defined
in~\eqref{eq:J}. The quantity $I(q)$ measures the cost of the noise shift,
whereas $J(q)\ge1$ requires every path ending at the observation point to
pay at least one unit of action. We explain a way to arrive at the trial
potential $q_*$; the argument below motivates an ansatz rather than assuming
that a minimizer must have this form.

\paragraph{Formal multipliers and the amplitude.}
We write the path constraints as
\[
\mathcal A_q(\gamma):=\int_0^1
\left[\frac12\dot\gamma(s)^2+q(s,\gamma(s))\right]\dd s\ge1,
\qquad \gamma\in\mathcal H.
\]
To explain the sign and form of the Lagrangian, recall that a minimization
problem with objective $F(x)$ and constraints $g_i(x)\le0$ has Lagrangian
\[
L(x,\lambda)=F(x)+\sum_i\lambda_i g_i(x),\qquad \lambda_i\ge0.
\]
Here the objective is $I(q)$ and each path constraint is written as
$1-\mathcal A_q(\gamma)\le0$. For finitely many paths
$\gamma_1,\ldots,\gamma_n$, this gives
\[
\mathcal L_n(q,\lambda)=I(q)
+\sum_{i=1}^n\lambda_i\bigl(1-\mathcal A_q(\gamma_i)\bigr),
\qquad \lambda_i\ge0.
\]
Formally extending this construction
to all paths, introduce a finite nonnegative multiplier measure
$\Lambda(\dd\gamma)$ and consider
\[
\mathcal L(q,\Lambda)=\frac12\int_0^1\int_\R q(s,y)^2\dd y\dd s
+\int_{\mathcal H}\bigl(1-\mathcal A_q(\gamma)\bigr)\Lambda(\dd\gamma).
\]
Suppose the time marginals
of this weighted collection of paths have a density $\rho$, so that
\begin{align}\label{eq:rho}
\int_\R\varphi(y)\rho(s,y)\dd y
=\int_{\mathcal H}\varphi(\gamma(s))\Lambda(\dd\gamma)
\end{align}
for bounded test functions $\varphi$. The terms in $\mathcal L(q,\Lambda)$ depending on $q$ are then
\[
\frac12\int q^2-\int q\rho
=\frac12\int(q-\rho)^2-\frac12\int\rho^2,
\]
where these integrals are over $[0,1]\times\R$ and the calculation assumes
$\rho\in L^2$. Minimization over $q$ therefore gives the formal condition
$q=\rho$. 

Since paths in $\mathcal H$ have a free starting point and a common endpoint
at zero, seek active paths that contract by a common scale,
\[
\gamma_z(s)=z\ell(s),\qquad |z|\le1,\qquad
\ell(s)>0\ (s<1),\quad \ell(1)=0.
\]
This common contraction is an ansatz. We further assume that $\Lambda$
is concentrated on this family and that its weights have a density
$w(z)\dd z$ in the path label $z$. Precisely, this means
\[
\int_{\mathcal H}F(\gamma)\Lambda(\dd\gamma)
=\int_{-1}^1F(\gamma_z)w(z)\dd z
\]
for bounded measurable functions $F$ on path space. 
Taking $F(\gamma)=\varphi(\gamma(s))$ in this identity and using the
original definition of $\rho$ in \eqref{eq:rho}, we obtain, for fixed $s<1$,
\[
\int_\R\varphi(y)\rho(s,y)\dd y
=\int_{-1}^1\varphi(z\ell(s))w(z)\dd z.
\]
Changing variables $y=z\ell(s)$ on the right-hand side gives
\[
\int_\R\varphi(y)\rho(s,y)\dd y
=\int_{-\ell(s)}^{\ell(s)}\varphi(y)
\frac1{\ell(s)}w\left(\frac y{\ell(s)}\right)\dd y.
\]
Since this holds for every bounded measurable test function $\varphi$,
\[
q(s,y)=\rho(s,y)=\frac1{\ell(s)}w\left(\frac y{\ell(s)}\right),
\qquad\text{for almost every }y\in\R,
\]
where $w$ is extended by zero outside $[-1,1]$. 

\paragraph{Stationary paths and the quadratic profile.}
It remains to discover the function $w$. For smooth interior paths,
stationarity of $\mathcal A_q$ under variations
$\gamma+\varepsilon\eta$, with $\eta\in C_c^\infty((0,1))$, gives
\[
0=\int_0^1\left[\dot\gamma\dot\eta
+\partial_yq(s,\gamma(s))\eta\right]\dd s
=\int_0^1\left[-\ddot\gamma+\partial_yq(s,\gamma(s))\right]\eta\dd s.
\]
Consequently $\ddot\gamma=\partial_yq(s,\gamma)$ wherever the profile is
smooth. Substitution of $\gamma_z=z\ell$ and
$q(s,y)=\ell(s)^{-1}w(y/\ell(s))$ yields
\[
z\ell''(s)=\ell(s)^{-2}w'(z),
\qquad w'(z)=\ell(s)^2\ell''(s)z.
\]
The left side is independent of $s$, so this ansatz requires
$\ell^2\ell''$ to be constant. For a collapsing profile, write this
constant as $-2m$, with $m>0$. Integration in $z$ gives
\[
\ell''=-\frac{2m}{\ell^2},\qquad w(z)=C-mz^2.
\]
Seeking a profile that vanishes continuously at the edges $z=\pm1$
fixes $C=m$. Extending it by zero outside the interval gives
\[
w(z)=m(1-z^2)_+,
\qquad
q(s,y)=\frac m{\ell(s)}
\left(1-\frac{y^2}{\ell(s)^2}\right)_+.
\]

\paragraph{Boundary conditions and normalization.}
The kinetic energy of a path is
$\frac12\int_0^1\dot\gamma(s)^2\dd s$. Along the proposed paths,
\[
\mathcal A_q(\gamma_z)=z^2K+(1-z^2)V,
\qquad
K=\frac12\int_0^1\ell'(s)^2\dd s,
\quad V=m\int_0^1\frac{\dd s}{\ell(s)}.
\]
Thus $K=V=1$ makes every path in this family active: paths near the center
pay more potential cost and less kinetic cost, while paths near the edge
do the reverse. The free initial point yields the natural boundary
condition $\dot\gamma_z(0)=0$, hence $\ell'(0)=0$; this follows from the
initial boundary term in the first variation when $\eta(0)$ is arbitrary
and $\eta(1)=0$.
Writing $L_0=\ell(0)$, the first integral of this equation is
\[
\ell'(s)^2=4m\left(\frac1{\ell(s)}-\frac1{L_0}\right).
\]
By the calculations in Lemmas~\ref{lem:ell-existence} and~\ref{lem:ell}, the collapse time and the potential contribution are
\[
T_{\mathrm{coll}}=\frac{\pi L_0^{3/2}}{4\sqrt m},
\qquad
V=\frac\pi2\sqrt{mL_0}.
\]
Imposing $T_{\mathrm{coll}}=1$ and $V=1$ determines
$
m=\frac{\sqrt2}{\pi}, L_0=\frac{2\sqrt2}{\pi}
$
and the resulting solution also satisfies $K=1$ by~\eqref{eq:ell-integrals}.
These are precisely the constants and potential used in
Section~\ref{sec:control}. Proposition~\ref{prop:qstar} turns this motivation
into a rigorous admissibility argument.

\bigskip
\noindent
\textbf{Acknowledgments}.
 F.P. was
supported in part by 
National Key R\&D Program of China (No. 2022YFA 1006500).  The author acknowledges the use of ChatGPT.

\end{appendix}

\medskip
\noindent
\textsc{Fei Pu, Laboratory of Mathematics and Complex Systems,
School of Mathematical Sciences, Beijing Normal University, 100875, Beijing, China}

\noindent
\textit{Email address:} \texttt{fei.pu@bnu.edu.cn}

\end{document}